\documentclass[11pt,a4paper,twoside]{article}
\usepackage[T1]{fontenc}
\usepackage[textwidth=420pt,textheight=622pt,inner=96pt,top=95pt,headheight=15pt,headsep=9pt]{geometry}
\usepackage{amsmath,amsthm,graphicx}
\usepackage{newtxtext}
\usepackage[subscriptcorrection]{newtxmath}
\usepackage{microtype}
\usepackage{enumitem}
\usepackage{titlesec,fancyhdr}
\usepackage{indentfirst}
\usepackage{caption}
\usepackage[authoryear,round]{natbib}
\usepackage[hidelinks]{hyperref}
\hypersetup{
  pdftitle={A sharp boundary for cross-validated lasso penalties},
  pdfauthor={Liping Zhu and Jiayi Jiang}
}
\titleformat{\section}{\centering\normalfont\scshape}{\thesection.}{.75em}{}
\titleformat{\subsection}{\centering\normalfont\itshape}{\thesubsection}{.75em}{}
\titlespacing{\section}{0pt}{14pt plus 2pt minus 2pt}{5pt}
\titlespacing{\subsection}{0pt}{11pt plus 2pt minus 2pt}{5pt}
\renewcommand{\thesubsection}{\thesection\texorpdfstring{\ensuremath{\cdot}}{.}\arabic{subsection}}
\newtheoremstyle{result}{6pt}{6pt}{\itshape}{1em}{\scshape}{.}{.6em}{}
\theoremstyle{result}
\newtheorem{theorem}{Theorem}
\newtheorem{corollary}{Corollary}
\setlist[enumerate]{label=\arabic*.,leftmargin=*,itemsep=2pt,topsep=4pt,parsep=0pt}
\newcommand{\defn}{\mathrel{\mathop{=}\limits^{\scriptscriptstyle\mathrm{def}}}}
\newcommand{\pr}{\operatorname{pr}}
\newcommand{\toprob}{\stackrel{p}{\longrightarrow}}
\newcommand{\T}{\mathrm{T}}

\renewenvironment{abstract}
  {\par\begingroup\centerline{\textsc{Summary}}\smallskip}
  {\par\endgroup}
\begin{document}
\raggedbottom
\clubpenalty=10000
\widowpenalty=10000
\setlength{\emergencystretch}{1em}
\thispagestyle{empty}
\begin{center}
\vspace*{21pt}
{\Large\bfseries A sharp boundary for cross-validated lasso penalties\par}
\medskip
\textsc{By Liping Zhu and Jiayi Jiang}\\[3pt]
\textit{Institute of Statistics and Big Data, Renmin University of China,\\
Beijing 100872, China}\\[3pt]
zhu.liping@ruc.edu.cn\qquad jiayijiang@ruc.edu.cn
\end{center}
\medskip

\begin{abstract}
The lasso penalty that minimizes prediction risk can change
with the training sample size. We establish a sharp boundary
for penalty inflation under fixed $K$-fold cross-validation.
Consider a Gaussian linear model with $p$ independent standard
normal predictors and $n$ observations, where $p/n\to\rho>0$.
The limiting $K$-fold penalty exceeds the optimal full-sample
penalty for every admissible signal distribution if and only
if $\rho\le(K-1)/(2K-1)$. Above this boundary, equally strong
signals can require opposite adjustments to the same limiting
$K$-fold penalty. We propose a penalty adjustment which uses
the mean number of predictors selected per training fit and does
not increase limiting full-sample risk. We also consider
equicorrelation and first-order autoregressive dependence in the
supplementary material.
\end{abstract}


\section{Introduction}

Should we adjust the lasso penalty selected by cross-validation
when refitting on the full sample, and if so, by how much?
With $K$ fixed and folds of equal size, each training fit uses
$n/r$ observations, where $r\defn K/(K-1)$. Both the training and
full-sample fits use all $p$ predictors, but the penalty that minimizes
prediction risk can differ between the two sample sizes.

Stone (1974) distinguished choosing a prediction rule from
assessing its accuracy. Burman (1989) proposed a correction for
the bias in estimated prediction error due to smaller training
samples. Training sample size also affects model selection
(Shao, 1997). In histogram regression, fixed-fold cross-validation
can penalize model size too heavily (Arlot \& Celisse, 2010). Tibshirani
(1996, \S4) used five-fold cross-validation to choose the lasso
constraint on a normalized scale. For ridge regression under a
random-effects model, Liu \& Dobriban (2020) proposed multiplying
the selected penalty by the training fraction $1/r$ before refitting.
For the lasso, even the direction of the adjustment can depend on
the signal distribution.

Studies of the cross-validated lasso have established
risk consistency (Homrighausen \& McDonald, 2017) and prediction
error bounds under sparsity (Chetverikov et al., 2021).
Choudhury \& Das (2026) studied fixed-fold tuning in fixed dimension.
Miolane \& Montanari (2021) bounded the excess prediction error
of fixed-fold tuning when $p$ and $n$ grow proportionally.
These risk bounds do not tell us how the selected penalty differs
from the optimal full-sample penalty. For the lasso with Model-X
knockoffs, Weinstein et al.\ (2023) showed that the limiting $K$-fold
penalty minimizes prediction risk at the training sample size.

For the lasso, we establish a sharp boundary for penalty
inflation under fixed $K$-fold cross-validation
(Theorem~\ref{th:boundary}).
Consider a Gaussian linear model with independent standard normal
predictors and $p/n\to\rho>0$. Since $p/(n/r)\to r\rho$,
we write $\lambda^*_{r\rho}$ and $\lambda^*_\rho$ for the penalties
that minimize limiting prediction risk in the training and full
samples, respectively. If $\rho\le(K-1)/(2K-1)$, then
$\lambda^*_{r\rho}>\lambda^*_\rho$ for every admissible signal distribution.
Above the boundary, the limiting $K$-fold penalty $\lambda^*_{r\rho}$
can exceed, equal or fall below $\lambda^*_\rho$ as the signal distribution
varies. For centred Gaussian signals, the training fraction correction
still gives $\lambda^*_{r\rho}/r>\lambda^*_\rho$ for every $\rho>0$.

For $\lambda>\lambda^*_\rho$, limiting full-sample risk increases
strictly with $\lambda$. We establish a sharp lower bound on
$\lambda^*_{r\rho}/\lambda^*_\rho$ and use it to determine when
and by how much to reduce the limiting $K$-fold penalty
(Theorem~\ref{th:adjust}).
Let $\overline d$ be the mean number of predictors selected per
training fit at the penalty chosen by $K$-fold cross-validation.
We reduce the selected penalty if $\overline d/n<(K-1)/(2K-1)$
and keep it otherwise. Compared with the unadjusted penalty,
this rule does not increase limiting full-sample prediction risk.
The risk reduction is strict when $\overline d/n$ converges to a
value below $(K-1)/(2K-1)$, even for $\rho$ above this boundary.

For each $\rho$ above the boundary, two signals with the same second moment
can have the same limits for the selected $K$-fold penalty,
minimum validation error and proportion of predictors selected
in training. One signal can require a higher penalty on the full
sample and the other a lower one (Theorem~\ref{th:matched}).
For any finite set of training fractions in $(0,1)$, we can choose
the two signals so that all three limits agree at each fraction.

We also study correlated predictors (\S{}S3 of the
supplementary material). For signals symmetric about zero, fixed
equicorrelation $0\le a<1$ preserves the sharp boundary and the
risk guarantee for the count-based adjustment. Under positive
first-order autoregressive dependence, changing only the signs
of strong coefficients can reverse the penalty shift.

\section{Prediction risk and lasso tuning}\label{sec:criteria}

Consider the linear model $y=X\beta+\varepsilon$. The data matrix
$X$ has independent rows $x_i^\T$ with $x_i\sim N_p(0,I_p)$.
The error vector $\varepsilon\sim N_n(0,\sigma^2I_n)$ is independent
of $X$, with $\sigma^2>0$.
Suppose that $p/n\to\rho\in(0,\infty)$ as $n,p\to\infty$.
Let $P$ denote the limiting distribution of the scaled coefficients
$p^{1/2}\beta_j$ and let $\Theta\sim P$.
Assume that the deterministic coefficient vector
$\beta=(\beta_1,\ldots,\beta_p)^\T$ satisfies
\[
 p^{-1}\sum_{j=1}^p 1(p^{1/2}\beta_j\le x)
 \longrightarrow \pr(\Theta\le x),\qquad
 \|\beta\|^2\longrightarrow E(\Theta^2)\in(0,\infty),
\]
where $1(\cdot)$ is the indicator and the first limit holds at
every $x$ for which $\pr(\Theta=x)=0$.

For a sample $D_m$ of size $m$ and $\lambda>0$, define the lasso estimator by
\begin{equation}\label{eq:objective}
 \widehat{\beta}_{m,\lambda}\defn
 \mathop{\rm arg\,min}_{b\in\mathbb R^p}
 \bigl\{(2m)^{-1}\|y-Xb\|^2
         +\lambda p^{-1/2}\|b\|_1\bigr\},
\end{equation}
where $X$ and $y$ are the data matrix and response vector for $D_m$.
For fixed $\lambda$, the coefficient $\lambda p^{-1/2}$ of $\|b\|_1$
is the same in training and full-sample fits.
For an independent draw $(x_0,y_0)$ from the model, the conditional
prediction risk is
\[
 R_m(\lambda)\defn E\bigl\{(y_0-x_0^\T\widehat{\beta}_{m,\lambda})^2\mid D_m\bigr\}
 =\sigma^2+\|\widehat{\beta}_{m,\lambda}-\beta\|^2.
\]
When $p/m\to\gamma>0$, let $R_\gamma(\lambda)$ denote the probability
limit of $R_m(\lambda)$. Here $\gamma=\rho$ for the full sample
and $\gamma=r\rho$ for a training sample. The optimal penalty
$\lambda^*_\gamma(P)$ uniquely minimizes $R_\gamma$ over $\lambda>0$.
We omit $P$ when the signal distribution is clear.

For fixed $K\ge2$, split the sample into equal folds
$I_1,\ldots,I_K$ independently of the data. Omitting observation
$i$ or fold $I_k$ gives the lasso estimate $\widehat{\beta}_\lambda^{(-i)}$
or $\widehat{\beta}_\lambda^{(-I_k)}$, respectively.
With full-sample fitted values $\widehat{y}_\lambda=X\widehat{\beta}_{n,\lambda}$,
the leave-one-out, $K$-fold and generalized cross-validation scores are
\begin{align}
 L_n(\lambda)&\defn n^{-1}\sum_{i=1}^n
 (y_i-x_i^\T\widehat{\beta}_\lambda^{(-i)})^2,\nonumber\\
 F_{n,K}(\lambda)&\defn n^{-1}\sum_{k=1}^K\sum_{i\in I_k}
 (y_i-x_i^\T\widehat{\beta}_\lambda^{(-I_k)})^2,\nonumber\\
 G_n(\lambda)&\defn n^{-1}\|y-\widehat{y}_\lambda\|^2/(1-d_\lambda/n)^2.\label{eq:gcv}
\end{align}
For a linear fit, $d_\lambda$ is the trace of the smoother matrix
(Golub et al., 1979). For the lasso, we use
$d_\lambda\defn\|\widehat{\beta}_{n,\lambda}\|_0$, the number of nonzero
coefficients in the full-sample fit (Zou et al., 2007).
Under the Gaussian model, for each fixed $\lambda>0$ this count equals
$\operatorname{tr}(\partial\widehat y_\lambda/\partial y^\T)$
almost surely (Tibshirani \& Taylor, 2012).
Thus $d_\lambda/n$ measures the average influence of each response
on its own fitted value. At the same positive residual sum of squares,
a fit with fewer nonzero coefficients has a lower $G_n(\lambda)$.
We set $G_n(\lambda)=+\infty$ if $d_\lambda=n$. For least squares,
Shao (1997, Theorem~4) related the asymptotic behaviour of
generalized cross-validation to that of AIC and distinguished
prediction accuracy from consistent model selection.
For each of the three validation scores, we choose a measurable
$o_p(1)$-minimizer over a compact interval $T\subset(0,\infty)$.
In particular, the penalty $\widehat{\lambda}\in T$ selected by
$K$-fold cross-validation satisfies
\[
 F_{n,K}(\widehat{\lambda})-\inf_{\lambda\in T}F_{n,K}(\lambda)\toprob0.
\]

\section{Theoretical results}
\subsection{A sharp boundary for penalty inflation}

The $K$-fold score $F_{n,K}(\lambda)$ estimates the limiting risk
$R_{r\rho}(\lambda)$ of a training fit. After refitting we aim to minimize
$R_\rho(\lambda)$. We define the penalty shift by
\[
 \Delta_K(P,\rho)\defn \lambda^*_{r\rho}(P)-\lambda^*_\rho(P).
\]
The limiting $K$-fold penalty exceeds $\lambda^*_\rho$ for a positive
shift and falls below it for a negative shift. Theorem~\ref{th:boundary}
gives the largest $\rho$ for which all admissible signals have
a positive shift.

\begin{theorem}\label{th:boundary}
Assume the Gaussian model in \S\ref{sec:criteria} with fixed
$\sigma^2>0$ and $p/n\to\rho\in(0,\infty)$ as $n,p\to\infty$.
Suppose that the empirical distribution of the scaled coefficients
$p^{1/2}\beta_j$ converges weakly to $P$ and that
$\|\beta\|^2\to E(\Theta^2)\in(0,\infty)$, where $\Theta\sim P$.
For fixed $K\ge2$, form $K$ equal folds independently of the
data and let $r=K/(K-1)$.
\begin{enumerate}
\item If $0<\rho\le(K-1)/(2K-1)$, then $\Delta_K(P,\rho)>0$
for every admissible signal distribution $P$.
\item For every $\rho>(K-1)/(2K-1)$, the shift can be positive,
negative or zero as $P$ varies. All three cases occur both among
distributions of bounded support and among distributions with
smooth, everywhere positive densities.
\item If $P=N(0,B)$ with $B>0$, then $\lambda^*_{r\rho}>r \lambda^*_\rho$
for every $\rho>0$.
\end{enumerate}
\end{theorem}

The boundary is $1/3$, $4/9$ and $9/19$ for two, five and ten folds,
respectively, and approaches $1/2$ from below as $K$ increases.
For a given signal distribution, the shift need not change sign
at the boundary. For centred Gaussian signals, the limiting
five-fold penalty exceeds the optimal full-sample penalty by
more than $25\%$ for every $\rho>0$.

For each $\rho>0$, the $K$-fold score $F_{n,K}$ converges to
$R_{r\rho}$. The full-sample risk $R_n$, leave-one-out score $L_n$
and generalized cross-validation score $G_n$ converge to $R_\rho$.
All four limits hold uniformly in probability on $T$.
If $\lambda^*_\rho$ and $\lambda^*_{r\rho}$ lie in the interior of $T$,
uniqueness gives $\widehat{\lambda}\toprob\lambda^*_{r\rho}$, while the
$o_p(1)$-minimizers of $R_n$, $L_n$ and $G_n$ converge in probability
to $\lambda^*_\rho$. These penalty limits also hold on grids spanning
$T$ with maximum spacing tending to zero.

Section~S1$\cdot$1 of the supplementary material
proves the limits for $F_{n,K}$ and $R_n$ and applies Celentano
et al.\ (2023, Theorem~9) to $G_n$. For exact leave-one-out
validation, we bound the effect of deleting one observation by local
quadratic growth of the lasso objective (\S{}S1$\cdot$5).
Rahnama Rad \& Maleki (2020) studied approximate leave-one-out
validation and Zou et al.\ (2025) studied refits with a positive
quadratic penalty term.

To explain the boundary, we use the risk equations of Bayati \&
Montanari (2012) and the analysis of soft thresholding by Mousavi
et al.\ (2018). Let $Z\sim N(0,1)$ be independent of $\Theta$
and let $\phi$ denote the standard normal density. Define the soft-thresholding
function $\eta_q(w)\defn\mathrm{sign}(w)(|w|-q)_+$ and the selection
probability $A(q,u)\defn\pr(|\Theta/u^{1/2}+Z|>q)$.
For $\gamma,\lambda>0$, the effective variance $u=u_\gamma(\lambda)>0$
and standardized threshold $q>0$ uniquely solve
\[
 \begin{aligned}
 u&=\gamma\sigma^2+\gamma E[\{\eta_{qu^{1/2}}(\Theta+u^{1/2}Z)-\Theta\}^2],\\
 \lambda&=qu^{1/2}\{1-\gamma A(q,u)\}.
 \end{aligned}
\]
The limiting prediction risk is $R_\gamma(\lambda)=u_\gamma(\lambda)/\gamma$.
At penalty $\lambda$, the proportion of predictors selected in a
sample of size $m$ converges in probability to $A(q,u)$. Dividing
the number selected by $m$ gives the limit $\gamma A(q,u)$.

For fixed $u$, the mean squared error of
$\eta_{qu^{1/2}}(\Theta+u^{1/2}Z)$ as an estimator of $\Theta$
is minimized at the unique solution $q=q(u)$ of
\[
 qA(q,u)=E\{\phi(q-|\Theta|/u^{1/2})+\phi(q+|\Theta|/u^{1/2})\}.
\]
Let $M(u)$ denote the mean squared error at $q=q(u)$.
The optimal effective variance $u_\gamma^*\defn u_\gamma(\lambda_\gamma^*)$
is the unique solution of $u=\gamma\{\sigma^2+M(u)\}$.
Write $q_\gamma=q(u_\gamma^*)$ and $A_\gamma=A(q_\gamma,u_\gamma^*)$.
The calibration equation gives the optimal penalty
\begin{equation}\label{eq:factor-shift}
 \lambda^*_\gamma=q_\gamma(u_\gamma^*)^{1/2}(1-\gamma A_\gamma).
\end{equation}
As $\gamma$ increases, a fall in $1-\gamma A_\gamma$ can offset
a rise in the optimal threshold $q_\gamma(u_\gamma^*)^{1/2}$.
The quantity $(\lambda_\gamma^*)^2/\{\gamma(1-\gamma A_\gamma)\}$
increases strictly with $\gamma$ and $A_\gamma$ decreases
(\S{}S1$\cdot$1 of the supplementary material).
Comparing the optimal penalties at $\rho$ and $r\rho$ gives
$\lambda^*_{r\rho}>\lambda^*_\rho$ whenever $(1+r)\rho A_\rho\le1$.
Since $A_\rho\le1$, this condition holds for
$0<\rho\le(K-1)/(2K-1)$.

For $P=N(0,B)$, Corollary~\ref{th:lasso} lets us compute the penalty
shift and the excess full-sample risk at $\lambda^*_{r\rho}$.
Dividing the threshold $qu^{1/2}$ by the standard deviation of
$\Theta+u^{1/2}Z$ gives $k\defn qu^{1/2}/(B+u)^{1/2}$.
Define $H(k)\defn(1+k^2)\pr(|Z|>k)-2k\phi(k)$.
For $0<\gamma<1$, each $k>0$ gives an effective variance
$u=u_\gamma\{\lambda_\gamma(k)\}$ and a positive penalty $\lambda_\gamma(k)$, where
\begin{equation}\label{eq:se}
\begin{aligned}
 u&=\gamma[\sigma^2+B\{1+H(k)-2\pr(|Z|>k)\}]/\{1-\gamma H(k)\},\\
 \lambda_\gamma(k)&=k(B+u)^{1/2}\{1-\gamma\pr(|Z|>k)\}.
\end{aligned}
\end{equation}

\begin{corollary}\label{th:lasso}
Under the assumptions of Theorem~\ref{th:boundary}, let $P=N(0,B)$
with $B>0$ and $0<\rho<1-1/K$. For each $\gamma\in\{\rho,r\rho\}$,
the limiting risk is $R_\gamma\{\lambda_\gamma(k)\}=u/\gamma$
with $u$ given by \eqref{eq:se}. The unique optimal penalty is
$\lambda_\gamma^*=\lambda_\gamma(k_\gamma)$, where $k_\gamma$ is
the unique positive solution of
\begin{equation}\label{eq:opt}
 k\pr(Z>k)/\phi(k)=u/(B+u).
\end{equation}
\end{corollary}

The restriction $\rho<1-1/K$ lets us use \eqref{eq:se} for
both training and full-sample fits. As $\gamma\downarrow0$,
$\lambda^*_\gamma=(2/\pi)^{1/2}\gamma\sigma^2/B^{1/2}+O(\gamma^2)$.
Thus $\lambda^*_{1.25\rho}/\lambda^*_\rho$ approaches $1.25$ from above as
$\rho\downarrow0$. For $B=\sigma^2=1$ and $\rho=0.4$, the
limiting five-fold penalty $0.4389$ exceeds the optimal full-sample
penalty $0.3421$ by $28.3\%$. The limiting full-sample risk at
$0.4389$ is only $0.5\%$ above its minimum.

\subsection{Penalty adjustment and prediction risk}\label{sec:adjust}

Let $d_k(\lambda)\defn\|\widehat{\beta}_\lambda^{(-I_k)}\|_0$ denote the number
of predictors selected at penalty $\lambda$ with fold $k$ omitted.
At the $K$-fold penalty $\widehat{\lambda}$, the mean count is
\[
 \overline d\defn K^{-1}\sum_{k=1}^K d_k(\widehat{\lambda}).
\]
Using the uniform sparsity bound of Celentano et al.\ (2023, proof
of Theorem~9), we show in \S{}S1$\cdot$1 of the
supplementary material that $d_k(\lambda)/p$ converges in probability
to $A(q,u)$ uniformly on $T$, with $\gamma=r\rho$.
Under the conditions of Theorem~\ref{th:adjust},
the $K$-fold penalty satisfies $\widehat{\lambda}\toprob \lambda^*_{r\rho}$.
Uniform convergence of $d_k(\lambda)/p$ and continuity of its limit give
$d_k(\widehat{\lambda})/p\toprob A_{r\rho}$ for each fold and hence
$\overline d/p\toprob A_{r\rho}$ (\S{}S1$\cdot$3).
Thus $\overline d/n\toprob\kappa$, where $\kappa\defn\rho A_{r\rho}$.
Comparing $(\lambda_\gamma^*)^2/\{\gamma(1-\gamma A_\gamma)\}$
at $\gamma=\rho$ and $r\rho$ and using $A_{r\rho}\le A_\rho$ gives
\[
 (\lambda^*_{r\rho}/\lambda^*_\rho)^2
 > r(1-r\kappa)/(1-\rho A_\rho)
 \ge r(1-r\kappa)/(1-\kappa).
\]
The lower bound $r(1-r\kappa)/(1-\kappa)$ exceeds one if and
only if $\kappa<(K-1)/(2K-1)$. In that case, multiplying $\lambda^*_{r\rho}$ by
the reciprocal square root of the bound reduces the penalty but
keeps it above $\lambda^*_\rho$. We estimate $\kappa$ by $\overline d/n$
and refit on all $n$ observations at $\widetilde{\lambda}\defn c(\overline d/n)\widehat{\lambda}$, where
\begin{equation}\label{eq:adjust}
 c(\kappa)\defn
 \begin{cases}
 [(1-\kappa)/\{r(1-r\kappa)\}]^{1/2},&0\le\kappa<(K-1)/(2K-1),\\
 1,&\kappa\ge(K-1)/(2K-1).
 \end{cases}
\end{equation}
The adjusted penalty need not lie on the search grid. For example,
with five folds, $n=900$ and a mean count of $180$, the multiplier
in \eqref{eq:adjust} is approximately $0.924$, reducing the penalty
by $7.6\%$.
If the counts are unavailable, replacing $\overline d$ by $p$
gives the dimension-based adjustment $c(p/n)\widehat{\lambda}$.

\begin{theorem}\leavevmode\label{th:adjust}
Under the assumptions of Theorem~\ref{th:boundary}, fix $K$, $\rho$ and $\sigma^2$.
\begin{enumerate}
\item Over all signal distributions $P$ with a finite positive second moment,
\begin{equation}\label{eq:inf}
 \inf_P\{\lambda^*_{r\rho}(P)/\lambda^*_\rho(P)\}=
 \begin{cases}
 \{r(1-r\rho)/(1-\rho)\}^{1/2},&0<\rho<1/r,\\
 0,&\rho\ge1/r.
 \end{cases}
\end{equation}
For $0<\kappa<\min(\rho,1/r)$, restricting $P$ to distributions
with $\rho A_{r\rho}(P)=\kappa$ raises the infimum to
\mbox{$\{r(1-r\kappa)/(1-\kappa)\}^{1/2}$}.
Neither infimum is attained.
\item Fix $P$. Let $\widehat{\lambda}$ be an $o_p(1)$-minimizer of $F_{n,K}$
over a compact interval $T\subset(0,\infty)$ containing $\lambda^*_\rho$
and $\lambda^*_{r\rho}$ in its interior. Then
\[
 \overline d/n\toprob\kappa=\rho A_{r\rho},\qquad
 \widetilde{\lambda}\toprob c(\kappa)\lambda^*_{r\rho},\qquad
 c(p/n)\widehat{\lambda}\toprob c(\rho)\lambda^*_{r\rho}.
\]
For $\widehat{\lambda}$ and both adjusted penalties, the full-sample risk
converges in probability to $R_\rho$ at the corresponding limiting penalty.
If $\kappa<(K-1)/(2K-1)$, then
\[
 \begin{aligned}
 \lambda^*_\rho&<c(\kappa)\lambda^*_{r\rho}<c(\rho)\lambda^*_{r\rho}\le \lambda^*_{r\rho},\\
 R_\rho(\lambda^*_\rho)&<R_\rho\{c(\kappa)\lambda^*_{r\rho}\}
 <R_\rho\{c(\rho)\lambda^*_{r\rho}\}\le R_\rho(\lambda^*_{r\rho}).
 \end{aligned}
\]
If $\kappa\ge(K-1)/(2K-1)$, then $c(\kappa)=c(\rho)=1$ since $\kappa\le\rho$.
\end{enumerate}
\end{theorem}

Even when $\rho>(K-1)/(2K-1)$, the training fits can select so few
predictors that $\kappa<(K-1)/(2K-1)$. The count-based adjustment
then gives lower limiting full-sample risk than either the unadjusted or the
dimension-based penalty. For $\kappa\le(K-1)/(2K-1)$, $c(\kappa)$
is the smallest multiplier that keeps the limiting adjusted penalty
at or above $\lambda^*_\rho(P)$ for all $P$ with $\rho A_{r\rho}(P)=\kappa$.

Under the conditions of Theorem~\ref{th:adjust}, the excess risk
at the unadjusted penalty $\widehat{\lambda}$ satisfies
\[
 R_n(\widehat{\lambda})-\inf_{\lambda\in T}R_n(\lambda)
 \toprob R_\rho(\lambda^*_{r\rho})-R_\rho(\lambda^*_\rho).
\]
Since $\lambda^*_\rho$ is unique, the limiting excess risk is positive
if and only if $\Delta_K(P,\rho)\ne0$. Now let $K\to\infty$ after
taking $n,p\to\infty$ with $p/n\to\rho$. Then
$\Delta_K(P,\rho)=\rho(\lambda^*_\rho)'/(K-1)+O\{(K-1)^{-2}\}$,
where the prime denotes differentiation with respect to $\rho$.
For nonzero shifts,
\begin{equation}\label{eq:cost-shift}
 R_\rho(\lambda^*_{r\rho})-R_\rho(\lambda^*_\rho)
 =2^{-1}R_\rho''(\lambda^*_\rho)\Delta_K(P,\rho)^2
 +o\{\Delta_K(P,\rho)^2\}.
\end{equation}
Here $R_\rho''(\lambda^*_\rho)>0$ is the second derivative in $\lambda$
at the optimum. For small shifts, the limiting excess risk is
approximately proportional to $\Delta_K(P,\rho)^2$.

\subsection{Opposite penalty shifts}\label{sec:matched}

For $\kappa\ge(K-1)/(2K-1)$, the count-based adjustment leaves the
limiting $K$-fold penalty unchanged. When $\kappa=(K-1)/(2K-1)$,
the lower bound on $\lambda^*_{r\rho}/\lambda^*_\rho$ is one and is
unattained, so $\lambda^*_{r\rho}>\lambda^*_\rho$ (Theorem~\ref{th:adjust}).
For every $\rho$ above the boundary, two signals can have the same
$\kappa>(K-1)/(2K-1)$
and opposite shifts even when their limiting $K$-fold penalties
and minimum validation errors agree.

\begin{theorem}\leavevmode\label{th:matched}
Under the model in \S\ref{sec:criteria}, fix $K\ge2$,
$\rho>(K-1)/(2K-1)$ and $\sigma^2>0$. There exist two signal
distributions $P_1$ and $P_2$ with the same second moment and
smooth, everywhere positive densities symmetric about zero such that
\begin{enumerate}
\item the two distributions yield the same limiting $K$-fold
cross-validation penalty $\lambda^*_{r\rho}$, minimum validation error
$R_{r\rho}(\lambda^*_{r\rho})$ and proportion $A_{r\rho}$ of predictors
selected in the training fits,
\item the two optimal full-sample penalties lie on opposite sides
of $\lambda^*_{r\rho}$.
\end{enumerate}
For any prescribed finite set of additional values $\gamma>\rho$,
we can choose $P_1$ and $P_2$ to satisfy both parts and give the same
$\lambda^*_\gamma$, $R_\gamma(\lambda^*_\gamma)$ and $A_\gamma$ at each such $\gamma$.
\end{theorem}

If $\lambda^*_{r\rho}$ lies in the interior of $T$, then for both
signals in Theorem~\ref{th:matched}, $\widehat{\lambda}$,
$F_{n,K}(\widehat{\lambda})$ and $\overline d/p$ converge in probability
to $\lambda^*_{r\rho}$, $R_{r\rho}(\lambda^*_{r\rho})$ and $A_{r\rho}$,
respectively. The optimal full-sample penalties lie on opposite
sides of $\lambda^*_{r\rho}$. A deterministic rule based only on
the three limits assigns the same penalty $\lambda$ to both signals,
even if their common second moment and noise variance are known.
By the triangle inequality, the larger of the two absolute errors satisfies
\[
 \max\{|\lambda-\lambda^*_\rho(P_1)|,\,|\lambda-\lambda^*_\rho(P_2)|\}
 \ge 2^{-1}|\lambda^*_\rho(P_1)-\lambda^*_\rho(P_2)|.
\]
Since each risk curve has a unique minimum, at least one signal
has positive limiting excess risk at $\lambda$. At $\rho=1.08$, for example,
two discrete signals share all three five-fold limits
(\S{}S5$\cdot$2 of the supplementary material).
Both have $\kappa\approx0.787>4/9$, so the count-based adjustment
keeps the common penalty of $0.1485$. The optimal full-sample
penalties are $0.1918$ and $0.1074$.

\subsection{Signal strength and sparsity}

To study the effects of signal strength and sparsity, let $\Theta=LU$
with $L>0$, $\alpha\defn\pr(U=0)\in(0,1)$ and $E(U^2)<\infty$.
Define $q_\infty(\alpha)$ and $A_\infty(\alpha)$ as the unique
positive solution of
\[
 q_\infty(\alpha)A_\infty(\alpha)=2\alpha\phi\{q_\infty(\alpha)\},\qquad
 A_\infty(\alpha)=1-\alpha+\alpha\pr\{|Z|>q_\infty(\alpha)\}.
\]
The threshold $q_\infty(\alpha)$ also appears in the noise-sensitivity
calculation of Donoho et al.\ (2011). We first take the proportional
limit at fixed $L$ and then let $L\to\infty$. If $r\rho A_\infty(\alpha)<1$,
then for each $\gamma\in\{\rho,r\rho\}$ the optimal standardized
threshold $q_\gamma$ converges to $q_\infty(\alpha)$ and the corresponding
selection probability $A_\gamma$ converges to $A_\infty(\alpha)$.
The optimal penalty satisfies
\begin{equation}\label{eq:strong-shift}
 \lambda^*_\gamma\longrightarrow q_\infty(\alpha)\sigma
 \bigl[\gamma\{1-\gamma A_\infty(\alpha)\}\bigr]^{1/2}.
\end{equation}
By \eqref{eq:strong-shift}, the strong-signal limit of $\Delta_K(P,\rho)$
has the same sign as $(K-1)/(2K-1)-\rho A_\infty(\alpha)$.
If $\rho A_\infty(\alpha)<(K-1)/(2K-1)$, the count-based adjustment
recovers the optimal full-sample penalty in the strong-signal limit,
with \mbox{$c(\rho A_{r\rho})\lambda^*_{r\rho}/\lambda^*_\rho\to1$}.

The strong-signal limit changes sign at
$\rho=(K-1)/\{(2K-1)A_\infty(\alpha)\}$. This value rises with
$\alpha$ because $A_\infty(\alpha)$ decreases. For five folds
it rises from $0.5604$ at $\alpha=0.55$ to $1.3517$ at $\alpha=0.90$.
As $\alpha\downarrow0$, $A_\infty(\alpha)\to1$ and the crossing
approaches the boundary in Theorem~\ref{th:boundary} from above.

For small $\rho$, the size of the penalty shift depends on the
behaviour of $P$ near zero. Keep $P$, $K$ and $\sigma^2$ fixed
and let $\gamma\downarrow0$ after taking the proportional limit.
If $P$ has mass $\alpha\in(0,1)$ at zero, then
$\lambda^*_\gamma\sim q_\infty(\alpha)\sigma\gamma^{1/2}$.
If $P$ has a continuous density $f$ near zero with $f(0)>0$, then
$\lambda^*_\gamma\sim2f(0)\sigma^2\gamma$. Applying these results at
$\gamma=\rho$ and $r\rho$ shows that $\lambda^*_{r\rho}/\lambda^*_\rho$
tends to $r^{1/2}$ when $P$ has mass at zero and to $r$ under
the density condition.

\section{Numerical results}
\subsection{Penalty shifts}

\begin{figure}[!htbp]
{\centering\includegraphics[width=\linewidth]{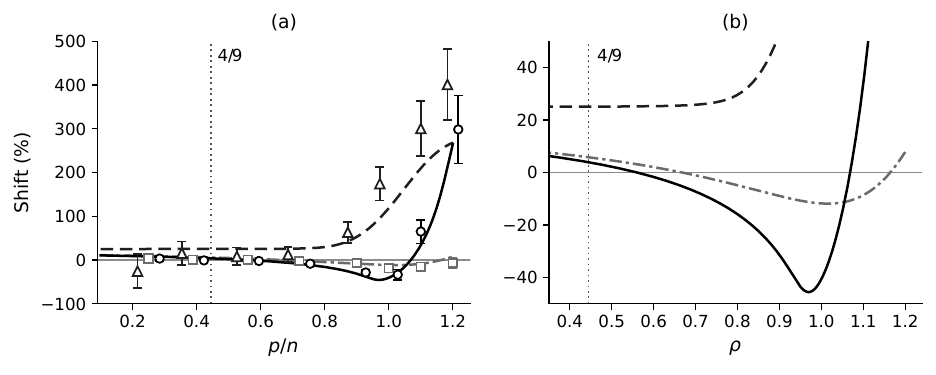}\par}
\caption[Relative five-fold penalty shifts]{Relative five-fold penalty shifts for Gaussian (dashed curves,
triangles), spike--normal (dash-dotted curves, squares) and three-point
signals (solid curves, circles). Curves show $100\Delta_5(P,\rho)/\lambda_\rho^*$.
Symbols show simulated means, offset horizontally for clarity, with bars
at $\pm2$ Monte Carlo standard errors. Dotted vertical lines mark $4/9$.
Panel (b) enlarges the theoretical shifts near zero.}\label{fig:law-shift}
\end{figure}

We compared five-fold penalty shifts for three signals of equal
strength (Table~\ref{tab:shift-pop} and Fig.~\ref{fig:law-shift}).
Throughout this section $\sigma^2=1$. We used \eqref{eq:factor-shift}
to compute the limiting penalties for all $\rho$, including $\rho\ge1$.
For the Gaussian signal $N(0,101.25)$, the limiting shift is
positive for every $\rho>0$. Both sparse signals have mass $0.55$
at zero. The nonzero component is $N(0,225)$ for the spike--normal
signal and assigns equal probability to $-15$ and $15$ for the
three-point signal. Theorem~\ref{th:boundary} gives a positive
shift for every signal when $\rho\le4/9$. For both sparse signals,
\eqref{eq:strong-shift} applies when
$\rho<1/\{rA_\infty(0.55)\}\approx1.009$ and gives a sign change
at $\rho\approx0.56$ in the strong-signal limit.
At the strength used here, the limiting shift is negative over
approximately $(0.56,1.07)$ for the three-point signal and
$(0.67,1.16)$ for the spike--normal signal. Thus at $\rho=0.60$
the shifts have opposite signs despite equal strength and sparsity.
For the three-point signal at $\rho=0.72$, the fall in
$1-\gamma A_\gamma$ in \eqref{eq:factor-shift} more than offsets
the rise in the threshold as $\gamma$ increases from $0.72$ to
$0.90$. The five-fold penalty is then $8.7\%$ below $\lambda^*_\rho$.

\begin{table}[!htbp]
\caption{Limiting five-fold penalty shifts and excess risk after
refitting for signals of equal strength}\label{tab:shift-pop}
\centering\small
\begin{tabular}{lrrrrr}
Signal law & $\rho$ & $\lambda^*_{\rho}$ & $\lambda^*_{1.25\rho}$ & Shift & Excess risk \\[2pt]
Gaussian & 0.25 & 0.0198 & 0.0248 & $+0.0050$ & 0.00006 \\
Gaussian & 0.72 & 0.0573 & 0.0722 & $+0.0149$ & 0.00755 \\
Gaussian & 1.10 & 0.1024 & 0.3173 & $+0.2149$ & 1.72035 \\
Gaussian & 1.20 & 0.1457 & 0.5361 & $+0.3905$ & 1.98819 \\
\noalign{\vskip 2pt}
Spike--normal & 0.25 & 0.2298 & 0.2508 & $+0.0210$ & 0.00056 \\
Spike--normal & 0.72 & 0.3093 & 0.3038 & $-0.0055$ & 0.00013 \\
Spike--normal & 1.10 & 0.2803 & 0.2561 & $-0.0243$ & 0.00806 \\
Spike--normal & 1.20 & 0.2655 & 0.2863 & $+0.0208$ & 0.00626 \\
\noalign{\vskip 2pt}
Three-point & 0.25 & 0.2196 & 0.2379 & $+0.0182$ & 0.00045 \\
Three-point & 0.72 & 0.2727 & 0.2490 & $-0.0236$ & 0.00339 \\
Three-point & 1.10 & 0.1839 & 0.2461 & $+0.0623$ & 0.17367 \\
Three-point & 1.20 & 0.1291 & 0.4719 & $+0.3428$ & 5.16111 \\
\end{tabular}
\end{table}

Figure~\ref{fig:law-shift}(a) compares simulated and limiting
shifts. At each of eight values of $p/n$, we generated 200 independent
samples of size $200$. The signals shared the predictors, errors and folds.
For each sparse signal, we rounded $0.45p$ to the nearest integer
to obtain the number of nonzero coefficients. We rescaled all three
signals to give $\|\beta\|^2=101.25$. We used
300 penalties from $0.0001$ to $9$, equally spaced on the square-root
scale. In each sample, the five-fold and oracle penalties minimized
$F_{n,5}$ and $R_n$, respectively, on this grid. We subtracted the
oracle penalty from the five-fold penalty and expressed the mean
difference as a percentage of $\lambda^*_\rho$. We computed the
theoretical shifts over all $\lambda>0$. At $p/n=1.1$, both sparse signals had
99 nonzero coefficients. The mean relative shifts for the spike--normal
and three-point signals were $-15.3\%$ and $+65.0\%$, respectively,
compared with theoretical shifts of $-8.7\%$ and $+33.9\%$. In four
of the 24 settings, the simulated mean shift and the theoretical
shift had opposite signs. All four error bars included zero, but
only one included the theoretical shift.

We examined the first sign change for the three-point signal
more closely in a separate simulation at $n=200$
(Table~\ref{tab:shift-finite}). The nonzero scaled coefficients
alternated between $-15$ and $15$, with $22$, $50$ and $65$ such
coefficients for $p=50$, $112$ and $144$, respectively. We used
a common grid of 30 equally spaced penalties from $0.02$ to $0.60$.
Both the simulated mean and theoretical shifts were positive at $p/n=0.25$ and
negative at $p/n=0.72$. At $p/n=0.56$, the mean shift was
$-0.0014$, with a Monte Carlo standard error of $0.0033$.
Both limiting risk curves attain their grid minima at $0.28$.
The theoretical shift is zero on this grid and $0.000048$
over all $\lambda>0$.

\begin{table}[!htbp]
\caption{Five-fold tuning for the three-point signal with
$n=200$ and 800 samples at each $p/n$}\label{tab:shift-finite}
\centering\small
\setlength{\tabcolsep}{7pt}
\begin{tabular}{rrr@{\hspace{24pt}}rrr}
 & \multicolumn{2}{c@{\hspace{24pt}}}{Mean penalty} & \multicolumn{3}{c}{Penalty shift}\\[1pt]
$p/n$ & Oracle & Five-fold & Mean & Standard error & Theory \\[2pt]
0.25 & 0.2288 & 0.2394 & $+0.0106$ & 0.0035 & $+0.0182$ \\
0.56 & 0.2740 & 0.2727 & $-0.0014$ & 0.0033 & $+0.000048$ \\
0.72 & 0.2718 & 0.2476 & $-0.0242$ & 0.0033 & $-0.0236$ \\
\end{tabular}
\end{table}

Other signals can give a negative shift just above the five-fold
boundary of $4/9$. For a signal with mass $5\%$ at zero and the
rest split equally between $-25$ and $25$, the limiting shifts
at $\rho=0.44$, $4/9$ and $0.45$ are
$0.0000511$, $0.0000071$ and $-0.0000492$, respectively.
To assess the sharpness of \eqref{eq:inf}, we fixed the nonzero
magnitudes at $2000$. For each $\rho$, we chose three values of
$\alpha$ so that $A_\infty(\alpha)$ fell below $\min\{1,1/(r\rho)\}$
by $0.05$, $0.005$ and $0.0005$, respectively.
As $A_\infty(\alpha)$ increased,
$\lambda^*_{r\rho}/\lambda^*_\rho$ fell from $1.07362$ to $1.07047$ at
$\rho=0.25$, close to the lower bound of $1.07044$. At $\rho=4/9$,
the same quotient fell from $1.01076$ to $1.00011$, towards its
lower bound of one. At $\rho=1.2$, it fell from $0.60048$ to
$0.06836$, towards its lower bound of zero.

With $n=200$ and $p=240$, we compared two three-point signals at
the fixed theoretical penalties $\lambda^*_{1.2}$ and $\lambda^*_{1.5}$.
For both signals, replacing
$\lambda^*_{1.2}$ by $\lambda^*_{1.5}$ lowered mean five-fold validation error but
raised mean full-sample prediction risk. With $20\%$ of the scaled
coefficients at $\pm30$ and the rest zero, the mean risk increase
over 400 samples was $0.0112$, close to the limiting increase of
$0.012$. The Monte Carlo standard error was $0.0022$. With $45\%$ at $\pm15$
and the rest zero, mean risk rose from $19.49$ to $23.86$ over
240 samples. The absolute increase was $4.37$, with a Monte Carlo
standard error of $0.26$. This represents a $22.4\%$ increase
relative to the mean risk at $\lambda^*_{1.2}$.
The limiting increase was $5.16$, or $27.3\%$ of $R_{1.2}(\lambda^*_{1.2})$.

\subsection{The number of folds}

We compared five-fold, leave-one-out and generalized cross-validation
for a standard Gaussian signal at $p/n=0.4$. We took standard normal
quantiles at probabilities $(j-1/2)/p$ for $j=1,\ldots,p$ and rescaled
the resulting vector to give $\|\beta\|=1$. At each $n$, we used
the same 120 samples and a common grid of 32 penalties from $0.025$
to $0.800$ for all three methods (Table~\ref{tab:lasso}). At $n=600$,
the mean five-fold penalty exceeded the mean leave-one-out penalty
by $0.0965$, close to the theoretical difference of $0.0968$. Mean
full-sample risk was $0.0029$ higher for five-fold than for
leave-one-out cross-validation. The Monte Carlo standard errors
were $0.0094$ for the penalty difference and $0.0020$ for the risk difference.

\begin{table}[htbp]
\caption{Mean penalties ($\pm$ one Monte Carlo standard error) and
limits under continuous search for a standard Gaussian signal
at $p/n=0.4$}\label{tab:lasso}
\centering\small\begin{tabular}{lrrrr}
$n$ & Oracle & Leave-one-out & Five-fold & Generalized CV\\[2pt]
100 & $0.3535\,{\pm}\,0.014$ & $0.3790\,{\pm}\,0.016$ & $0.4675\,{\pm}\,0.017$ & $0.3583\,{\pm}\,0.015$\\
300 & $0.3683\,{\pm}\,0.0078$ & $0.3654\,{\pm}\,0.012$ & $0.4502\,{\pm}\,0.013$ & $0.3650\,{\pm}\,0.013$\\
600 & $0.3423\,{\pm}\,0.0058$ & $0.3460\,{\pm}\,0.0095$ & $0.4425\,{\pm}\,0.0070$ & $0.3548\,{\pm}\,0.010$\\[2pt]
Limit & 0.3421 & 0.3421 & 0.4389 & 0.3421\\
\end{tabular}\end{table}

\begin{figure}[!htbp]
{\centering\includegraphics[width=\linewidth]{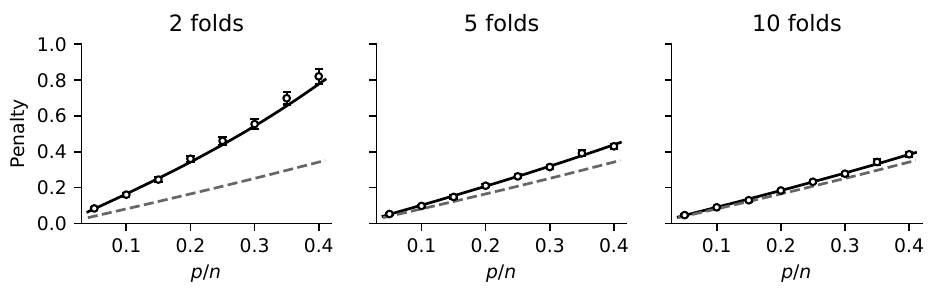}\par}
\caption[Lasso penalties for a standard Gaussian signal]{Lasso penalties for a standard Gaussian signal. Solid curves
show $\lambda^*_{r\rho}$ and dashed curves show $\lambda^*_\rho$. Circles show
mean cross-validated penalties at $n=600$, with bars at $\pm2$
Monte Carlo standard errors.}\label{fig:fold}
\end{figure}

In a separate experiment with a standard Gaussian signal, we
compared two, five and ten folds on the same 100 samples of size
$600$ at each of eight equally spaced values of $p/n$ from $0.05$
to $0.40$. We used a common grid of 80 penalties
from $0.0125$ to $1.6$. At all eight values of $p/n$, the mean
selected penalty approached $\lambda^*_\rho$ from above as $K$ increased
(Fig.~\ref{fig:fold}). At $p/n=0.40$, the mean penalties for two,
five and ten folds were $0.8203$, $0.4301$ and $0.3858$, respectively,
compared with $\lambda^*_\rho=0.3421$. At $p/n=0.35$ and $0.40$, both
above the two-fold boundary of $1/3$, the mean two-fold penalty
exceeded $\lambda^*_\rho$, consistent with Theorem~\ref{th:boundary}.

At $p/n=0.40$, mean full-sample prediction risk fell by $0.1011$
from two to five folds and by a further $0.0030$ from five to ten
folds. The paired Monte Carlo standard errors were $0.0074$ and
$0.0013$, respectively.
The change from five to ten folds illustrates the quadratic
approximation in \eqref{eq:cost-shift}. The limiting penalty shift
fell from $0.0968$ to $0.0422$ and the limiting excess risk fell
by nearly $80\%$, from $0.00753$ to $0.00158$.

\subsection{Prediction after penalty adjustment}

We examined whether the count-based adjustment improves prediction
over both the unadjusted five-fold penalty and the dimension-based
adjustment. We used the Gaussian samples in Table~\ref{tab:lasso}
and the three-point samples at $p/n=0.25$ and $0.72$ in
Table~\ref{tab:shift-finite}, adding a sparser signal at $p/n=0.72$.
In each sample we refitted the lasso on all observations at $\widehat{\lambda}$,
$c(p/n)\widehat{\lambda}$ and $c(\overline d/n)\widehat{\lambda}$, without
rounding the adjusted penalties to the grid. Table~\ref{tab:adjustment}
compares the mean risk reductions relative to the unadjusted
five-fold penalty with their limits under a continuous search.
For the count-based adjustment, the limiting reduction is
\[
 R_\rho(\lambda^*_{r\rho})-R_\rho\{c(\rho A_{r\rho})\lambda^*_{r\rho}\}.
\]

\begin{table}[!t]
\caption{Five-fold penalties before and after adjustment using
$\overline d$. Percentages give the target proportion of nonzero
coefficients. Risk reductions are shown $\pm$ one paired Monte Carlo
standard error. Zeros indicate unchanged penalties}\label{tab:adjustment}
\centering\small
\setlength{\tabcolsep}{4.5pt}
\begin{tabular}{lrrr@{\hspace{15pt}}rr@{\hspace{16pt}}rr}
 & & & & \multicolumn{2}{c@{\hspace{16pt}}}{Penalty} & \multicolumn{2}{c}{Risk reduction}\\[1pt]
Signal & $p/n$ & $n$ & $\overline d/n$ & Five-fold & Adjusted & Using $p$ & Using $\overline d$\\[2pt]
Gaussian & 0.40 & Limit & 0.2514 & 0.4389 & 0.4101 & 0.00122 & 0.00362\\
 &  & 100 & 0.2488 & 0.4675 & 0.4348 & $0.00136\,{\pm}\,0.00033$ & $0.00603\,{\pm}\,0.0012$\\
 &  & 300 & 0.2521 & 0.4502 & 0.4198 & $0.00093\,{\pm}\,0.00021$ & $0.00363\,{\pm}\,0.00076$\\
 &  & 600 & 0.2514 & 0.4425 & 0.4132 & $0.00120\,{\pm}\,0.00012$ & $0.00385\,{\pm}\,0.00042$\\
\noalign{\vskip 2pt}
10\% & 0.72 & Limit & 0.2367 & 0.9076 & 0.8452 & 0 & 0.00140\\
 &  & 200 & 0.2387 & 0.9111 & 0.8481 & 0 & $0.00175\,{\pm}\,0.00044$\\
\noalign{\vskip 2pt}
45\% & 0.25 & Limit & 0.1983 & 0.2379 & 0.2196 & 0.00044 & 0.00045\\
 &  & 200 & 0.1978 & 0.2394 & 0.2209 & $0.00061\,{\pm}\,0.00014$ & $0.00076\,{\pm}\,0.00017$\\
\noalign{\vskip 2pt}
45\% & 0.72 & Limit & 0.5710 & 0.2490 & 0.2490 & 0 & 0\\
 &  & 200 & 0.5737 & 0.2476 & 0.2476 & 0 & 0\\
\end{tabular}
\end{table}

Below the five-fold boundary of $4/9$, both adjustments reduced
mean prediction risk, with larger reductions for the count-based
adjustment. The dimension-based adjustment reduces limiting excess
risk from $0.000447$ to $0.000009$ for the three-point signal at
$\rho=0.25$ and from $0.00753$ to $0.00631$ for the Gaussian signal
at $\rho=0.40$. For the Gaussian signal at $n=600$, mean risk fell
by $0.00120$ under the dimension-based adjustment and by $0.00385$
under the count-based adjustment. The additional reduction of
$0.00265$ was close to its limit of $0.00240$ and
had a Monte Carlo standard error of $0.00030$. The count-based
adjustment lowered risk relative to the unadjusted five-fold penalty
in 97 of 120 samples. In 94 of those 97 samples it also gave lower
risk than the dimension-based adjustment. At each sample size in
Table~\ref{tab:lasso}, the mean risk under the count-based adjustment
was within one paired Monte Carlo standard error of the mean risk
under each of leave-one-out and generalized cross-validation.

At $p/n=0.72>4/9$, the dimension-based adjustment left the five-fold
penalty unchanged for both three-point signals. Of the 144 scaled
coefficients, 14 and 65 had magnitude $15$ for the $10\%$ and
$45\%$ signals, respectively. The rest were zero. For the $10\%$
signal we used the first 400 data matrices and error vectors from
the $45\%$ setting and a grid of 30 penalties from \mbox{$0.05$ to $1.50$}.
The mean values of $\overline d/n$ were $0.2387$ and $0.5737$ for
the $10\%$ and $45\%$ signals, close to their respective limits of
$0.2367$ and $0.5710$. The condition $\overline d/n<4/9$ for reducing
the penalty held in all 400 samples for the $10\%$ signal and in
none of the 800 samples for the $45\%$ signal. For the $10\%$ signal the mean
five-fold penalty fell from $0.9111$ to $0.8481$ after adjustment,
close to the optimal full-sample penalty of $0.8452$. Compared with
the unadjusted five-fold penalty, the count-based adjustment lowered
mean risk by $0.00175$ and gave lower risk in 212 of the 400 samples.

A fixed grid can give a limiting count-based penalty below
$\lambda^*_\rho$. For the $10\%$ signal at $\rho=0.72$ and the $45\%$
signal at $\rho=0.25$, the limiting adjusted penalty under continuous
search exceeds $\lambda^*_\rho$ (Theorem~\ref{th:adjust}) but agrees
with it to four decimal places, in line with \eqref{eq:strong-shift}.
On the grid for the $10\%$ signal, the limiting five-fold score
is lowest at $0.9000$, where $\overline d/n\toprob0.2384$.
The count-based adjustment reduces this penalty to $0.8385$,
below the optimum of $0.8452$, and lowers limiting prediction
risk by $0.00106$ relative to the unadjusted grid choice.

\section{Discussion}

For independent standard Gaussian predictors, $(K-1)/(2K-1)$ is
the sharp boundary for lasso penalty inflation under fixed $K$-fold
cross-validation. At the boundary, the limiting $K$-fold penalty
exceeds the optimal full-sample penalty for every admissible signal
distribution. The percentage difference can be arbitrarily small,
so any fixed percentage reduction can take the penalty below
$\lambda^*_\rho$ for some signal distributions.

The count-based adjustment uses the existing training fits.
It reduces the selected $K$-fold penalty when $\overline d/n$
falls below $(K-1)/(2K-1)$, even for $\rho$ above this boundary.
Under the conditions of Theorem~\ref{th:adjust}, any such reduction
in the limiting penalty lowers full-sample risk. The gain can be
small when the risk curve is flat near its minimum.

Theorem~\ref{th:matched} shows that two signals can require opposite
adjustments even when the selected $K$-fold penalty, minimum
validation error and proportion of predictors selected in training
have the same limits. It remains open whether the full limiting
validation curve determines the direction of adjustment.
A second question is which covariance structures preserve the sharp
boundary. In \S{}S3 of the supplementary material, we
show that fixed equicorrelation preserves it for symmetric signals.
Under positive first-order autoregressive dependence, changing only
the signs of strong coefficients can reverse the shift.

\section*{Statement on AI use}
During the preparation of this work the authors used
OpenAI Codex (GPT-6) to improve the wording of the manuscript.
The authors take full responsibility for the content of the publication.
\section*{Supplementary material}
The supplementary material contains proofs of the main results,
extensions to correlated predictors, additional results for
least squares and further numerical experiments.
\setlength{\parfillskip}{0pt plus 1fil}

\end{document}